\documentclass[11pt,a4paper]{amsart}
\usepackage[T1]{fontenc}
\usepackage[utf8]{inputenc}
\usepackage{lmodern}
\usepackage[margin=1in]{geometry}
\usepackage{amsmath,amssymb,amsthm}
\usepackage{booktabs,array}
\usepackage{microtype}
\usepackage[hidelinks]{hyperref}
\usepackage{enumitem}
\usepackage{listings}
\newtheorem{theorem}{Theorem}[section]
\newtheorem{lemma}[theorem]{Lemma}

\newtheorem{corollary}[theorem]{Corollary}
\theoremstyle{definition}

\theoremstyle{remark}
\newtheorem{remark}[theorem]{Remark}
\DeclareMathOperator{\Cay}{Cay}
\DeclareMathOperator{\ord}{ord}

\title{Connected Cayley intersection density of rank-two abelian groups of prime-power order with a cyclic maximal subgroup}
\date{}
\begin{document}
\maketitle
\begin{center}
\textbf{Zahra Rabiei}\\
{\small Department of Mathematical Sciences, Yazd University, Yazd, Iran,\\ \texttt{9905855@stu.ac.ir}}\par
\medskip
\textbf{Mohammad A. Iranmanesh}\textsuperscript{*}\\
{\small Department of Mathematical Sciences, Yazd University, Yazd, Iran}\par
\smallskip
{\small \textsuperscript{*}Corresponding author: \texttt{iranmanesh@yazd.ac.ir}}
\end{center}


\maketitle

\begin{abstract}
The connected Cayley intersection density of a finite group is the largest
fraction of edges of a connected Cayley graph on that group that also belong to
its undirected power graph. We determine this density for direct products of two
cyclic groups whose orders are powers of the same prime, with one factor of
prime order and the other of larger order. We classify and count all optimal
connection sets. Each consists of the nonidentity elements of a fixed subgroup
of the Frattini subgroup and an inverse pair of generators from each of two
distinct cyclic maximal subgroups. A strict threshold inequality determines the
order of this fixed subgroup. For a fixed prime, the density tends to one as the
order of the larger factor increases. We also determine the maximum without the
connectedness requirement.
\end{abstract}



\section{Introduction}

For a finite group $G$, the undirected power graph $P(G)$ has vertex set $G$,
and two distinct vertices are adjacent if one is a power of the other~[3]. For
background on power graphs, we refer to~[2,6]. The enhanced power graph joins
two distinct elements when they generate a cyclic subgroup. The enhanced power
graph and the undirected power graph coincide when $G$ is a finite
$p$-group~[1].

Let $G$ be nontrivial, with identity $e$. A \emph{connection set} is a nonempty
set $S\subseteq G\setminus\{e\}$ such that $S=S^{-1}$. The undirected Cayley
graph $\Cay(G,S)$ has edges $\{g,gs\}$ for $g\in G$ and $s\in S$. We define
\[
\rho(G,S)=\frac{|E(\Cay(G,S))\cap E(P(G))|}{|E(\Cay(G,S))|},
\qquad
\rho_{\mathrm{gen}}(G)=\max_{\langle S\rangle=G}\rho(G,S),
\]
where the maximum is taken over connection sets. The generation condition is
equivalent to connectedness of $\Cay(G,S)$. We call the maximum taken over all
connection sets the \emph{unrestricted density}. The inclusion
$\Cay(G,S)\subseteq P(G)$ holds if and only if $\rho(G,S)=1$; both maximizations
allow values of $\rho(G,S)$ below $1$. Chattopadhyay and Panigrahi~[4] studied
relations between power graphs and unitary Cayley graphs of finite cyclic
groups, including containment after vertex deletion.

For $s\neq e$, let
\[
c_G(s)=|\{g\in G:\{g,gs\}\in E(P(G))\}|.
\]
Every undirected edge of $\Cay(G,S)$ corresponds to two ordered choices
$(g,s)$ and $(gs,s^{-1})$, including when $s=s^{-1}$. Consequently
\begin{equation}
\rho(G,S)=\frac{1}{|G|\,|S|}\sum_{s\in S}c_G(s).
\end{equation}

The connected density was introduced in~[8], where it is determined for several
families of groups and a general optimization over inversion orbits is given.
The level-set result in~[8, \S3.1] does not directly apply here: for the cyclic
factor $H$ of order $p^a$, the local counts outside $H$ are not constant, and
the elements of maximum local count do not generate $H$. The exact computations
reported in~[8, \S7.2] cover all noncyclic abelian groups of order at most
$100$, including the small members of the family considered here. In this paper
we give a uniform formula for the connected density of $C_{p^a}\times C_p$ for
every prime $p$ and every $a\ge 2$, classify and count all optimal connection
sets, and determine the asymptotic order of the density deficit for fixed $p$.
The key step is to calculate the minimum cost, in the optimization over
inversion orbits, of generating the Frattini quotient.

\section{Local counts}

A rank-two abelian $p$-group has the form $G\cong C_{p^a}\times C_{p^b}$ with
$a\ge b\ge 1$. Every maximal subgroup has index $p$ and hence contains
$G^p\cong C_{p^{a-1}}\times C_{p^{b-1}}$. Thus a cyclic maximal subgroup forces
$b=1$. Conversely, if $b=1$, the first direct factor is cyclic of index $p$ and
hence maximal. The case $a=1$ is treated in Remark~4.1.

Fix a prime $p$ and $a\ge 2$. Write
\[
G=\langle x\rangle\times\langle y\rangle,\qquad
p^a=\ord(x),\qquad \ord(y)=p,\qquad H=\langle x\rangle .
\]
Thus $|G|=p^{a+1}$. Feng, Ma and Wang~[5] describe the power graph in terms of
the inclusion poset of cyclic subgroups. For distinct elements $u,v$, power
adjacency means that $\langle u\rangle$ and $\langle v\rangle$ are comparable.
In a finite $p$-group this is equivalent to $\langle u,v\rangle$ being cyclic,
since the subgroups of a cyclic $p$-group form a chain. In particular, for
$s\neq e$, adjacency of $g$ and $gs$ is equivalent to cyclicity of
$\langle g,s\rangle$, since $\langle g,gs\rangle=\langle g,s\rangle$.

Thus the vertices counted by $c_G(s)$ are $s$ itself and its neighbors in
$P(G)$, so $c_G(s)=1+\deg_{P(G)}(s)$. Sehgal and Singh~[9] gave a general degree
formula for finite abelian $p$-groups. We give a direct proof of the
specialization needed here.

\begin{theorem}\label{thm:local}
If $s\in G\setminus\{e\}$ has order $p^k$, then
\[
c_G(s)=
\begin{cases}
p^k, & s\notin H,\\[2pt]
p^{a+1}-(p-1)p^k, & s\in H.
\end{cases}
\]
For $s\notin H$, the counted vertices are exactly the elements of $\langle s\rangle$.
The local count is $p^a$ exactly on the elements of order $p^a$, and its maximum
is $p^{a+1}-(p-1)p$, attained exactly on the elements of order $p$ in $H$.
\end{theorem}

\begin{proof}
Any element $z\notin H$ generates every cyclic subgroup that contains it.
Indeed, if $z=w^m$ for a generator $w$ of such a subgroup, then the nontrivial
image of $z$ in $G/H\cong C_p$ forces $p\nmid m$. Thus if $s\notin H$ and
$\langle g,s\rangle$ is cyclic, then it equals $\langle s\rangle$. Conversely
every $g\in\langle s\rangle$ is counted.

Let $s=x^u\in H$ have order $p^k$, where $1\le k\le a$, and choose
$1\le u<p^a$. Since $x$ has order $p^a$, we have $v_p(u)=a-k$. Every vertex
$g\in H$ is counted because $H$ is cyclic.

Now fix $b\in\{1,\dots,p-1\}$. Every vertex of the coset $Hy^b$ is uniquely of
the form $g=x^iy^b$, where $0\le i<p^a$. By the preceding observation,
$\langle g,s\rangle$ is cyclic if and only if $s\in\langle g\rangle$. In this
case, $g^m=s$ precisely when $p\mid m$ and $im\equiv u\pmod{p^a}$. Writing
$m=pt$, we obtain the congruence
\[
pi\,t\equiv u\pmod{p^a}.
\]
This congruence is solvable if and only if $\gcd(pi,p^a)\mid u$. Since
$v_p(u)=a-k$ and $k\ge 1$, this is equivalent to $p^{a-k}\nmid i$.

Thus the excluded values of $i$ are exactly the multiples of $p^{a-k}$ modulo
$p^a$ (including $i=0$). There are $p^k$ such values, so each of the $p-1$
cosets outside $H$ contributes $p^a-p^k$ vertices. Including the vertices of
$H$, we obtain
\[
p^a+(p-1)(p^a-p^k)=p^{a+1}-(p-1)p^k.
\]

If $k=a$, the count for $s\in H$ is $p^a$, and if $k<a$, it is strictly greater
than $p^a$. For $s\notin H$, the count is the order of $s$ and hence is at most
$p^a$. This proves that the count is $p^a$ precisely for the elements of order
$p^a$. The formula for $s\in H$ is strictly decreasing in $k$, so the maximum is
attained precisely at the elements of order $p$ in $H$.
\end{proof}

\begin{remark}
In particular, $\delta(P(G))=p-1$: the smallest local count is $p$, attained
when $s\notin H$ has order $p$. This agrees with the minimum-degree formula of
Panda and Krishna~[7] for finite abelian $p$-groups.
\end{remark}

\begin{corollary}\label{cor:unrestricted}
The unrestricted density is $1-(p-1)p^{-a}$. It is attained exactly by the
nonempty inverse-closed subsets of the nonidentity elements of the subgroup of
order $p$ in $H$.
\end{corollary}

\begin{proof}
By~(1), the unrestricted maximum cannot exceed the largest local count divided
by $p^{a+1}$, and equality holds precisely when every member of $S$ has that
count. The maximizing elements in Theorem~\ref{thm:local} form a nonempty
inverse-closed set.
\end{proof}

\section{Generation and candidate averages}

The Frattini subgroup of $G$ is
\[
\Phi=\Phi(G)=G^p=\langle x^p\rangle .
\]
Let $\pi\colon G\to G/\Phi$ be the quotient map, and regard
$G/\Phi\cong C_p^2$ as a two-dimensional vector space over $\mathbb{F}_p$. By the
Burnside basis theorem, a connection set $S$ generates $G$ if and only if
$\pi(S)$ spans $G/\Phi$. Equivalently, $\pi(S)$ contains two nonzero vectors
lying in distinct one-dimensional subspaces.

The maximal subgroups of $G$ are the inverse images of these one-dimensional
subspaces. Explicitly, they are
\[
M_c=\langle xy^c\rangle\ (0\le c<p),\qquad K=\langle x^p,y\rangle .
\]
Each $M_c$ is cyclic of order $p^a$, with $M_0=H$, and $M_c\cap M_d=\Phi$
whenever $c\neq d$. The elements of order $p^a$ are precisely those in
$G\setminus K$, and each such element belongs to a unique $M_c$.

Since $\pi(g^{-1})=-\pi(g)$, the images of the elements in an inversion orbit of
$g\notin\Phi$ span the same one-dimensional subspace. For the line $M_c/\Phi$, the
orbits with nonzero image are inverse pairs of elements of order $p^a$. For the
remaining line $K/\Phi$, every element of $K\setminus\Phi$ lies outside $H$ and
has order at most $p^{a-1}$.

For $1\le j\le a$, define
\[
c_j=p^{a+1}-(p-1)p^j,\qquad
W_j=4p^a+\sum_{k=1}^{j}\varphi(p^k)c_k,\qquad
\lambda_j=\frac{W_j}{p^j+3},
\]
where $\varphi$ denotes Euler's totient function. For $1\le j\le a-1$, let
$S_j$ consist of the nonidentity elements of the unique subgroup of $\Phi$ of
order $p^j$, together with two inverse pairs of elements of order $p^a$ chosen
from distinct cyclic maximal subgroups. Then $S_j$ generates $G$, has $p^j+3$
elements, and has total local count $W_j$. Thus $\lambda_j$ is the mean local
count over $S_j$. At $j=a$, the quantities $W_a$ and $\lambda_a$ are defined by
the same formulas, but $\Phi$ has no subgroup of order $p^a$, so this
interpretation does not apply.

Using $\varphi(p^k)=(p-1)p^{k-1}$ and evaluating the resulting geometric sums,
we obtain
\begin{equation}\label{eq:Wj}
W_j=p^a\bigl(p^{j+1}-p+4\bigr)-\frac{p(p-1)}{p+1}\bigl(p^{2j}-1\bigr),
\qquad 1\le j\le a.
\end{equation}

\begin{lemma}\label{lem:threshold}
Let $t=t(p,a)$ be the largest integer $j\in\{1,\dots,a-1\}$ satisfying
\begin{equation}\label{eq:threshold}
p^{2j}+3(p+1)p^j+p<4(p+1)p^a.
\end{equation}
Then $t$ exists and
\[
c_t>\lambda_t>c_{t+1}\ge p^a .
\]
In particular, the nonidentity elements with local count strictly greater than
$\lambda_t$ are precisely the nonidentity elements of the order-$p^t$ subgroup
of $\Phi$, and every other nonidentity element has local count strictly less than
$\lambda_t$.
\end{lemma}

\begin{proof}
Write $F(j)=p^{2j}+3(p+1)p^j+p$. The function $F(j)$ is strictly increasing in
$j$, and $F(1)=4p(p+1)<4(p+1)p^a$. At the other endpoint,
\[
F(a)-4(p+1)p^a=(p^a-p)(p^a-1)>0.
\]
Equality with $4(p+1)p^a$ cannot occur at $j=1$, since $F(1)<4(p+1)p^a$. For
$j\ge 2$ we compare the two sides modulo $p^2$: $F(j)\equiv p\pmod{p^2}$, whereas
$4(p+1)p^a\equiv 0\pmod{p^2}$ because $a\ge 2$. Hence the two sides are unequal
for every $j\ge 2$ as well. Thus $F(t)<4(p+1)p^a<F(t+1)$, including when
$t=a-1$.

By~\eqref{eq:Wj},
\[
(p^j+3)(c_j-\lambda_j)=\frac{p-1}{p+1}\Bigl(4(p+1)p^a-F(j)\Bigr).
\]
It follows that $c_t>\lambda_t$ and $\lambda_{t+1}>c_{t+1}$. By the definitions of
$W_j$ and $\lambda_j$,
\[
(p^{t+1}+3)(\lambda_{t+1}-c_{t+1})=(p^t+3)(\lambda_t-c_{t+1}).
\]
This identity also holds when $t=a-1$, since $W_a$ and $\lambda_a$ are defined
algebraically. Therefore
\[
c_t>\lambda_t>c_{t+1}\ge c_a=p^a .
\]

By Theorem~\ref{thm:local}, every element outside $H$ has local count at most
$p^a<\lambda_t$. For a nonidentity element of $H$ of order $p^j$, the local count
is $c_j$. Since the sequence $(c_j)$ is strictly decreasing, $c_j>\lambda_t$ if
and only if $j\le t$, and $c_j<\lambda_t$ otherwise. The elements of $H$ of order
dividing $p^t$ form its unique subgroup of order $p^t$. Since $t\le a-1$, this
subgroup is contained in $\Phi$, which proves the final assertion.
\end{proof}

\section{Connected density and optimal connection sets}

We determine the maximum density over all generating connection sets and
characterize the sets that attain it. We then count these sets and determine the
asymptotic order of the difference between the maximum density and~$1$.

\begin{theorem}\label{thm:main}
Let $t=t(p,a)$ be as in Lemma~\ref{lem:threshold}, and let $U_t$ be the set of
nonidentity elements of the unique subgroup of $\Phi$ of order $p^t$. Then
\[
\rho_{\mathrm{gen}}(G)=\frac{W_t}{p^{a+1}(p^t+3)}
=\frac{(p+1)p^a\bigl(p^{t+1}-p+4\bigr)-p(p-1)\bigl(p^{2t}-1\bigr)}
{(p+1)p^{a+1}(p^t+3)} .
\]
A generating connection set is optimal if and only if it is the union of $U_t$
and two inverse pairs of elements of order $p^a$, one from each of two distinct
cyclic maximal subgroups.
\end{theorem}

\begin{proof}
Set $\lambda=\lambda_t$. Following the average-to-sum comparison in
[8, \S3.2], we consider the sum $\sum_{s\in S}\bigl(c_G(s)-\lambda\bigr)$ over a
generating connection set $S$. By Lemma~\ref{lem:threshold}, the summand is positive on
$U_t$ and strictly negative on $G\setminus(U_t\cup\{e\})$. Since
\[
W_t=4p^a+\sum_{u\in U_t}c_G(u)=\lambda(|U_t|+4),
\]
we have
\[
\sum_{u\in U_t}\bigl(c_G(u)-\lambda\bigr)=4(\lambda-p^a).
\]

For an inversion orbit $O$ outside $\Phi$, define its \emph{deficit} by
\[
D(O)=\sum_{s\in O}\bigl(\lambda-c_G(s)\bigr).
\]
If $\pi(O)$ is contained in a line $M_c/\Phi$, then $O$ is an inverse pair of
elements of order $p^a$. By Theorem~\ref{thm:local}, both elements have local
count $p^a$, and hence $D(O)=2(\lambda-p^a)$.

Suppose instead that $\pi(O)$ is contained in $K/\Phi$. If $|O|=2$, then each
element of $O$ has order at most $p^{a-1}$ and, by Theorem~\ref{thm:local},
local count at most $p^{a-1}$. Thus
\[
D(O)\ge 2(\lambda-p^{a-1})>2(\lambda-p^a).
\]
If $|O|=1$, then $p=2$ and the unique element of $O$ is an involution with local
count $2$. For $p=2$, Theorem~\ref{thm:local} gives $2p^a-2$ as the maximum local
count among nonidentity elements. Since $\lambda$ is an average that includes
four terms equal to $p^a<2p^a-2$, while every remaining term is at most
$2p^a-2$, we have $\lambda<2p^a-2$. Consequently,
\[
D(O)=\lambda-2>2(\lambda-p^a).
\]

Since $S$ is inverse-closed and generates $G$, it contains inversion orbits whose
nonzero images lie in at least two distinct lines of $G/\Phi$. These orbits are
disjoint from $U_t\subseteq\Phi$. Therefore
\[
\sum_{s\in S\setminus U_t}\bigl(\lambda-c_G(s)\bigr)\ge 4(\lambda-p^a).
\]
Equality holds precisely when $S\setminus U_t$ consists of two inverse pairs
whose images lie in distinct lines of the form $M_c/\Phi$. Indeed, an orbit whose
image lies in $K/\Phi$ has strictly larger deficit, and every additional element
outside $U_t$ contributes a strictly positive deficit.

On the other hand,
\[
\sum_{s\in S\cap U_t}\bigl(c_G(s)-\lambda\bigr)\le 4(\lambda-p^a),
\]
with equality precisely when $U_t\subseteq S$. Combining the two inequalities
gives
\[
\sum_{s\in S}\bigl(c_G(s)-\lambda\bigr)\le 0.
\]
Thus the mean local count of $S$ is at most $\lambda$, and equality holds only
for sets of the stated form. Conversely, every set of the stated form is
inverse-closed and generates $G$, since the two inverse pairs have nonzero
images in distinct lines of $G/\Phi$. Such a set attains equality in both bounds.

Finally,~(1) gives $\rho_{\mathrm{gen}}(G)=\lambda/p^{a+1}$. Substituting
$\lambda=W_t/(p^t+3)$ and using~\eqref{eq:Wj} yields the stated formula.
\end{proof}

\begin{corollary}\label{cor:count}
The number of optimal connection sets, counted as distinct subsets of $G$, is
\[
\binom{p}{2}\left(\frac{\varphi(p^a)}{2}\right)^{2}
=\frac{p^{2a-1}(p-1)^3}{8}.
\]
In particular, for $G=C_4\times C_2$, the optimal connection set is unique, has
cardinality $5$, and attains density $11/20$.
\end{corollary}

\begin{proof}
By Theorem~\ref{thm:main}, every optimal connection set contains the same set
$U_t$. To complete the set, one chooses two distinct cyclic maximal subgroups and
one inverse pair of generators from each. Each cyclic maximal subgroup has
$\varphi(p^a)$ generators. Since $p^a>2$, none of these generators is its own
inverse, so each subgroup provides $\varphi(p^a)/2$ inverse pairs. Moreover,
distinct cyclic maximal subgroups intersect in $\Phi$, which contains no elements
of order $p^a$. Thus the chosen pairs determine their respective subgroups, and
the number of distinct choices is
\[
\binom{p}{2}\left(\frac{\varphi(p^a)}{2}\right)^{2}
=\frac{p^{2a-1}(p-1)^3}{8}.
\]
For $(p,a)=(2,2)$, we have $t=1$ and $W_1=22$. The formula gives one optimal set,
its cardinality is $5$, and Theorem~\ref{thm:main} gives density $11/20$.
\end{proof}

Table~\ref{tab:values} lists the optimal order level $t(p,a)$ and the
corresponding connected density for $p\in\{2,3\}$ and $2\le a\le 6$; it
illustrates how the optimal order level and the connected density vary with $a$
for $p=2$ and $p=3$. The entries for $a\le5$ agree with the exact computations
of~[8, \S7.2].

\begin{table}[htbp]
\centering
\caption{Optimal order level $t(p,a)$ and connected Cayley intersection density
of $C_{p^a}\times C_p$ for $p\in\{2,3\}$ and $2\le a\le 6$.}
\label{tab:values}
\begin{tabular}{lcccccc}
\toprule
$a$ & 2 & 3 & 4 & 5 & 6\\
\midrule
$t(2,a)$ & 1 & 2 & 3 & 3 & 4\\
$\rho_{\mathrm{gen}}(C_{2^a}\times C_2)$ & $11/20$ & $5/8$ & $123/176$ & $267/352$ & $1003/1216$\\[2pt]
$t(3,a)$ & 1 & 2 & 3 & 3 & 4\\
$\rho_{\mathrm{gen}}(C_{3^a}\times C_3)$ & $13/27$ & $53/81$ & $185/243$ & $3139/3645$ & $14003/15309$\\
\bottomrule
\end{tabular}
\end{table}

For fixed $p$, we write $f(a)=\Theta_p(g(a))$ if there exist constants
$C_1,C_2>0$, depending only on $p$, such that $C_1g(a)\le f(a)\le C_2g(a)$ for
all sufficiently large $a$.

\begin{corollary}\label{cor:asymptotic}
For each fixed prime $p$, as $a\to\infty$,
\[
1-\rho_{\mathrm{gen}}(C_{p^a}\times C_p)=\Theta_p\bigl(p^{-a/2}\bigr).
\]
\end{corollary}

\begin{proof}
Let $q=p^t$. By Lemma~\ref{lem:threshold}, the threshold
inequality~\eqref{eq:threshold} holds at $t$ and fails strictly at $t+1$. Hence
\[
q^2<4(p+1)p^a<(pq)^2+3(p+1)pq+p.
\]
Since $pq\ge p^2\ge p+2$ and $p\le 3pq$, we have
\[
3(p+1)pq+p\le 3(pq-1)pq+3pq=3(pq)^2.
\]
It follows that
\[
\sqrt{p+1}\,p^{a/2}<q<2\sqrt{p+1}\,p^{a/2},
\]
so $q=\Theta_p(p^{a/2})$.

By~\eqref{eq:Wj} and Theorem~\ref{thm:main},
\[
1-\rho_{\mathrm{gen}}(G)=\frac{4(p-1)}{p(q+3)}
+\frac{(p-1)(q^2-1)}{(p+1)p^a(q+3)}.
\]
For fixed $p$, the first term is $\Theta_p(q^{-1})$. Since
$0\le (q^2-1)/(q+3)\le q$, the second term lies between $0$ and
$\frac{p-1}{p+1}\frac{q}{p^a}$. As $q=\Theta_p(p^{a/2})$, the first term is
bounded above and below by positive constant multiples of $p^{-a/2}$, while the
second is bounded above by a constant multiple of $p^{-a/2}$. This proves the
assertion.
\end{proof}

For comparison, Corollary~\ref{cor:unrestricted} gives the unrestricted density
deficit as $(p-1)p^{-a}$.

\begin{remark}\label{rem:a1}
When $a=1$, the group is $C_p\times C_p$. For each $s\neq e$, the subgroup
$\langle g,s\rangle$ is cyclic if and only if $g\in\langle s\rangle$. Thus
$c_G(s)=p$ for every nonidentity element $s$. By~(1), every nonempty connection
set has density $1/p$, whether or not it generates $G$. This is the rank-two case
of the elementary abelian calculation in~[8].
\end{remark}


\begin{thebibliography}{9}

\bibitem{AACPNS}
G.~Aalipour, S.~Akbari, P.~J. Cameron, R.~Nikandish, F.~Shaveisi,
On the structure of the power graph and the enhanced power graph of a group,
Electron. J. Combin. 24 (2017) \#P3.16.

\bibitem{AKC}
J.~Abawajy, A.~Kelarev, M.~Chowdhury,
Power graphs: A survey,
Electron. J. Graph Theory Appl. 1 (2013) 125--147.

\bibitem{CGS}
I.~Chakrabarty, S.~Ghosh, M.~K. Sen,
Undirected power graphs of semigroups,
Semigroup Forum 78 (2009) 410--426.

\bibitem{CP}
S.~Chattopadhyay, P.~Panigrahi,
Some relations between power graphs and Cayley graphs,
J. Egyptian Math. Soc. 23 (2015) 457--462.

\bibitem{FMW}
M.~Feng, X.~Ma, K.~Wang,
The structure and metric dimension of the power graph of a finite group,
European J. Combin. 43 (2015) 82--97.

\bibitem{KSCT}
A.~Kumar, L.~Selvaganesh, P.~J. Cameron, T.~Tamizh Chelvam,
Recent developments on the power graph of finite groups---A survey,
AKCE Int. J. Graphs Comb. 18 (2021) 65--94.

\bibitem{PK}
R.~P. Panda, K.~V. Krishna,
On the minimum degree, edge-connectivity and connectivity of power graphs of
finite groups,
Comm. Algebra 46 (2018) 3182--3197.

\bibitem{RI}
Z.~Rabiei, M.~A. Iranmanesh,
Connected Cayley approximation of power graphs of finite groups,
arXiv:2611.26732 (2026).

\bibitem{SS}
A.~Sehgal, S.~N. Singh,
The degree of a vertex in the power graph of a finite abelian group,
Southeast Asian Bull. Math. 47 (2023) 289--296.

\end{thebibliography}
\end{document}